\documentclass[11pt]{amsart}
\usepackage[T1]{fontenc}
\usepackage{lmodern}
\usepackage[margin=1.15in]{geometry}
\usepackage{mathtools,hyperref}
\numberwithin{equation}{section}
\newtheorem{theorem}{Theorem}[section]
\newtheorem{thmA}{Theorem}[section]

\newtheorem{lemma}[theorem]{Lemma}
\newtheorem{corollary}[theorem]{Corollary}
\newtheorem*{cconj}{Chern Conjecture}
\DeclareMathOperator{\tr}{tr}
\hypersetup{
  hidelinks,
  pdfauthor={Juan Li, Shiyang Li, Zhiyuan Xu},
  pdftitle={Compactness of complete minimal hypersurfaces with constant cubic trace in spheres},
  pdfsubject={Compactness, the second gap, and rigidity at equality for complete minimal hypersurfaces}
}

\title[Compactness of Complete Minimal Hypersurfaces]{Compactness of complete minimal hypersurfaces with~constant cubic trace in spheres}
\author{Juan Li}
\address{School of Mathematics, Hangzhou Normal University, Hangzhou, China}
\email{juanli@zju.edu.cn}

\author{Shiyang Li}
\address{Zhejiang Shuren University, Zhejiang, China}
\email{lisycms@zjsru.edu.cn}

\author{Zhiyuan Xu}
\address{School of Mathematics, Hangzhou Normal University, Hangzhou, China}
\email{xuzy@hznu.edu.cn}
\thanks{Zhiyuan Xu is the corresponding author.}

\begin{document}

\begin{abstract}
Let $M^n$ be a complete connected minimal hypersurface of constant scalar curvature in the unit sphere. Denote by $S=|h|^2$ the squared norm of the second fundamental form and by $f_3=\tr(A^3)$ the cubic trace of the shape operator with respect to a local unit normal. Suppose that $f_3$ is constant on a nonempty open set. We prove that if $n<S\le2n$, then $M$ is compact. For $n\ge5$, we establish compactness by deriving a uniform upper bound for the lengths of minimizing geodesics, without assuming a positive lower bound for the Ricci curvature. The key is to test the geodesic index form on vector fields constructed from the shape operator. As a consequence, $S\le n$ or $S\ge2n$. At $S=2n$, the image is congruent to a minimal Cartan hypersurface of dimension $3$, $6$, $12$ or $24$.
\end{abstract}

\maketitle

\section{Introduction}

Let $X:M^n\to\mathbb S^{n+q}(1)$ be a minimal immersion of a closed connected manifold and denote by $S=|h|^2$ the squared norm of the second fundamental form. Simons~\cite{simons} proved that if $S\le\frac{n}{2-1/q}$, then either $S\equiv0$ and $M$ is totally geodesic or $S\equiv\frac{n}{2-1/q}$. In the latter case Chern--do Carmo--Kobayashi~\cite{cdk} classified the images as the minimal Clifford hypersurfaces for $q=1$ and the Veronese surface in $\mathbb S^4(1)$ for $n=q=2$. Lawson~\cite{lawson} independently obtained the classification for $q=1$. Li--Li~\cite{lili} improved the pinching constant to $\frac{2n}{3}$ for $q\ge3$. Under Simons' original bound, Magliaro--Mari--Roing--Savas-Halilaj~\cite{mmrs} extended the classification to complete immersions up to Riemannian covering.

In particular, for closed minimal hypersurfaces the only constant values of $S$ in $[0,n]$ are $0$ and $n$. The Gauss equation $\operatorname{Scal}_g=n(n-1)-S$ expresses this gap in terms of the scalar curvature. The following three versions of the Chern conjecture are due to Chern~\cite{chern,cdk}, Verstraelen--Montiel--Ros--Urbano~\cite{verstraelen} and Xu--Xu~\cite{xxpinch,xxsurvey}, respectively.

\begin{cconj}
Let $M^n$ be a closed connected minimal hypersurface in $\mathbb S^{n+1}(1)$.
\begin{enumerate}
\renewcommand{\theenumi}{\Alph{enumi}}
\item \textup{(Standard version)} For fixed $n$, the possible constant scalar curvatures form a discrete set.
\item \textup{(Refined version)} If $M$ has constant scalar curvature, then $M$ is isoparametric.
\item \textup{(Stronger version)} If the range of $S$ is contained in one of the intervals $[0,n]$, $[n,2n]$, $[2n,3n]$ or $[3n,5n]$, then $M$ is isoparametric and $S$ is identically equal to one of the endpoints. If $S\ge5n$, then $M$ is isoparametric and $S\equiv5n$.
\end{enumerate}
\end{cconj}

A minimal isoparametric hypersurface with $r$ distinct principal curvatures satisfies $S=(r-1)n$, where $r\in\{1,2,3,4,6\}$ by M\"unzner's theorem~\cite{munzner}. In particular, $S=n$ for the minimal Clifford hypersurfaces and $S=2n$ for the minimal Cartan hypersurfaces~\cite{cartan}.

For a closed minimal hypersurface with constant $S$, the second gap problem asks whether $S>n$ implies $S\ge2n$. The second pinching problem asks whether the pointwise bounds $n\le S\le2n$ alone imply that $M$ is isoparametric with $S\equiv n$ or $S\equiv2n$, as asserted in (C).

Peng--Terng~\cite{ptpinch} proved that for $n\le5$ there exists $\delta(n)>0$ such that
\[
 n\le S\le n+\delta(n)\quad\Longrightarrow\quad S\equiv n.
\]
Wei--Xu~\cite{weixu} extended this result to $n=6,7$ and Zhang~\cite{zhangpinch} to $n=8$. Ding--Xin~\cite{dingxin} obtained $\delta(n)=\frac{n}{23}$ for all $n\ge6$. Xu--Xu~\cite{xxpinch} and Lei--Xu--Xu~\cite{lxxpinch} improved the pinching constant to $\frac{n}{22}$ and $\frac{n}{18}$, respectively.

Assuming that $S$ is constant, Peng--Terng~\cite{ptconstant} proved in 1983 that $S>n$ implies $S>n+\frac{1}{12n}$ for closed minimal hypersurfaces. In dimension three they obtained the sharp bound $S\ge6$, which Cheng~\cite{cheng} extended to complete immersions. In $\mathbb S^4(1)$, de~Almeida--Brito~\cite{dabrito} proved isoparametricity in the closed case for constant nonnegative scalar curvature. Chang~\cite{chang} removed the sign restriction and Cheng--Wan~\cite{wan} extended the classification to complete immersions. Thus $S\in\{0,3,6\}$ in dimension three.

For $n\ge4$, Yang--Cheng~\cite{yc1998} proved that a closed minimal hypersurface with constant $S>n$ satisfies $S\ge\frac{4n}{3}$. Suh--Yang~\cite{suhyang} improved this bound to $S>\frac{10n}{7}$ and Chen~\cite{chen2026} to $S>\frac{85n}{59}$. In the complete case, Cheng--Li--Wei--Yin~\cite{clwy} obtained $S>\frac{3n}{2}$, which Li--Xu--Xu--Zhao~\cite{li} recently sharpened to $S>\frac{8n}{5}$.

Let $A$ be the shape operator for a local unit normal, so that $\langle AV,W\rangle=h(V,W)$. On a minimal hypersurface of constant scalar curvature, $\tr A=0$ and $\tr(A^2)=S$ are constant. Stronger estimates hold if the cubic trace $f_3=\tr(A^3)$ is also constant. For $n\ge3$, this is equivalent to constancy of the third mean curvature by Newton's identities. When $S$ and $f_3$ are constant and $S>n$, Yang--Cheng~\cite{yc1998} proved $S\ge\frac{5n}{3}$ in the closed case for $n\ge4$, and Cheng--Wei--Yamashiro~\cite{cwy} proved $S>1.8252n-0.712898$ in the complete case for $n\ge5$.

In $\mathbb S^5(1)$, He--Xu--Zhao~\cite{he} proved that a closed minimal hypersurface with constant $S$ and $f_3$ is isoparametric. This was previously known for $f_3=0$~\cite{dgw} or for nonnegative scalar curvature~\cite{spruck,tang}. The same conclusion holds with constant Gauss--Kronecker curvature in place of constant $f_3$~\cite{dengk,glly}. For complete minimal hypersurfaces in $\mathbb S^5(1)$ with constant $S$ and $f_3=0$, Cheng--Wei~\cite{chengwei} proved $S\le12$.

For closed minimal hypersurfaces with constant $S$ and $f_3$, Tan--Tang--Xie--Yan~\cite{ttxy} proved that in the embedded case the possible values of $S$ form a locally finite set for fixed $n$, even as $f_3$ varies. Without assuming embeddedness, Ge--Tan--Yan--Zhang~\cite{ge} showed that for $n\ge5$, $S>n$ implies $S\ge2n$, with equality precisely when the image is a minimal Cartan hypersurface. Independently, Guan~\cite{guan} obtained the same gap and local Cartan rigidity at equality for closed oriented hypersurfaces of dimension $n\ge3$.

The proofs in~\cite{ge,guan} use integral identities on closed hypersurfaces. Even constant principal curvatures do not ensure compactness. At $S=n$, the universal cover of a minimal Clifford hypersurface with a circle factor is complete and noncompact.

Our main result is the following compactness theorem.

\begin{thmA}\label{thm:main}
Let $X:M^n\to\mathbb S^{n+1}(1)$ be a complete minimal immersion of a connected manifold without boundary. Suppose that the squared norm $S$ of the second fundamental form is constant with $n<S\le2n$ and that, for a local choice of unit normal, the cubic trace $f_3$ is constant on a nonempty open subset of $M$. Then $M$ is compact.
\end{thmA}

The hypotheses of Theorem~\ref{thm:main} lift to the universal Riemannian cover of $M$. Hence the universal cover is also compact and $\pi_1(M)$ is finite.

For $n\ge5$, we prove Theorem~\ref{thm:main} by bounding the lengths of minimizing geodesics. For the induced metric $g$, the Gauss equation gives $\operatorname{Ric}_g(T,T)=n-1-|AT|^2$ for every unit tangent vector $T$. The bound $S\le2n$ alone does not yield the positive lower bound for the Ricci curvature required by the Bonnet--Myers theorem.

Along each minimizing geodesic, we construct vector fields from the shape operator and a parallel frame. Summing the corresponding index forms introduces a quadratic weight in the principal curvatures. We can vary the linear and constant terms of this weight without changing the covariant derivatives of the fields. The estimates in Section~\ref{sec:spectrum} allow us to choose these terms so that the curvature term exceeds the derivative term by a uniform positive amount. The nonnegativity of the index form then gives a uniform upper bound for the length of the geodesic. Compactness follows from the Hopf--Rinow theorem.

Combining Theorem~\ref{thm:main} with the rigidity results for closed minimal hypersurfaces~\cite{ge,guan}, we obtain the sharp second gap and the classification at equality.

\begin{corollary}\label{cor:gap}
Let $X:M^n\to\mathbb S^{n+1}(1)$ be a complete minimal immersion of a connected manifold without boundary. Suppose that $S$ is constant and that, for a local choice of unit normal, $f_3$ is constant on a nonempty open subset of $M$. If $S>n$, then $S\ge2n$. If $S=2n$, then $M$ is compact and $X(M)$ is congruent to a minimal Cartan hypersurface. Equality occurs precisely in dimensions $3,6,12,24$.
\end{corollary}

In the equality case of Corollary~\ref{cor:gap}, the principal curvatures are $0,\pm\sqrt{3}$. The Gauss equation gives $\operatorname{Ric}_g\ge(n-4)g$. Thus, for $n\ge5$, the Bonnet--Myers theorem yields
\[
 \operatorname{diam}_g M\le\pi\sqrt{\frac{n-1}{n-4}}.
\]

In higher codimension, constancy of $S$ alone does not ensure a gap above $n$. Firester--Tsiamis~\cite{firestertsiamis} constructed closed embedded minimal three-manifolds in $\mathbb S^7(1)$ whose constant values of $S$ are dense in $(3,4)$. For closed minimal submanifolds with flat normal bundle, Ge--Li--Zhang~\cite{glznormal} showed that if $S\le n$, then the image is totally geodesic or is a minimal Clifford hypersurface in a totally geodesic $\mathbb S^{n+1}(1)$. For $n\ge3$, $q\ge2$ and constant $S>n$, they further proved that $S>n+\delta(n,q)$ with $\delta(n,q)\ge\frac{n}{87}$~\cite{glzflat}. For complete immersions with flat normal bundle and constant $S>n$, Li--Xu--Xu--Zhao~\cite{li} obtained $S>\frac{8n}{5}$ for $n\ge4$.

For a unit normal $\xi$, let $A_\xi$ denote the shape operator in the direction $\xi$. In codimension one, the maximum of $\tr(A_\xi^3)$ over all unit normals is $|f_3|$. Combining Corollary~\ref{cor:gap} with the codimension reduction theorem of Li--Xu~\cite{lixu}, we obtain the following corollary.

\begin{corollary}\label{cor:higher-codimension}
Let $X:M^n\to\mathbb S^{n+q}(1)$ be a complete minimal immersion with flat normal bundle, where $M$ is connected without boundary, $n\ge3$ and $q\ge2$. Suppose that the squared norm $S$ of the second fundamental form is constant with $n<S\le2n$ and that the pointwise maximum of $\tr(A_\xi^3)$ over unit normals $\xi$ is constant on a nonempty open set. Then $S=2n$, and the image is congruent to a minimal Cartan hypersurface or to a standard minimal product of three spheres. In the Cartan case $M$ is compact and $n\in\{3,6,12,24\}$. In the product case $X:M\to X(M)$ is a Riemannian covering.
\end{corollary}

The paper is organized as follows. Section~\ref{sec:prelim} introduces the notation and establishes the differential identities. The pointed compactness lemma recalled there allows us to pass to complete limits on which the relevant extrema are attained. Section~\ref{sec:spectrum} uses these limits to estimate $|f_3|$ for $n\ge4$ and the normalized principal curvatures for $n\ge5$. In Section~\ref{sec:compact} we prove Theorem~\ref{thm:main} and Corollaries~\ref{cor:gap} and~\ref{cor:higher-codimension}.

\section{Preliminaries}\label{sec:prelim}

Let $X:M^n\to\mathbb S^{n+1}(1)$ be a complete minimal immersion, $n\ge4$. Denote by $g$ the induced metric on $M$ and by $\bar\nabla$ and $\nabla$ the Levi-Civita connections of $\mathbb S^{n+1}(1)$ and $M$, respectively. We choose a local orthonormal frame $e_1,\ldots,e_n,\nu$ along $M$ such that $e_1,\ldots,e_n$ are tangent to $M$ and $\nu$ is normal to $M$. With respect to the dual coframe $\theta_1,\ldots,\theta_n$ on $M$, the second fundamental form is
\[
 h=\sum_{i,j}h_{ij}\theta_i\otimes\theta_j,\qquad
 h_{ij}=\langle\bar\nabla_{e_i}e_j,\nu\rangle=h_{ji}.
\]
We write the components of $\nabla h$ and $\nabla^2 h$ as
\[
 h_{ijk}=(\nabla_{e_k}h)(e_i,e_j),\qquad
 h_{ijk\ell}=(\nabla_{e_\ell}\nabla h)(e_i,e_j,e_k).
\]

For smooth tangent vector fields $V,W,Z$ on $M$, we use the convention
\[
 R(V,W)Z=\nabla_V\nabla_W Z-\nabla_W\nabla_V Z-\nabla_{[V,W]}Z.
\]
We write
\[
 R_{ijk\ell}=\langle R(e_i,e_j)e_\ell,e_k\rangle.
\]
The Gauss and Codazzi equations are given by
\[
 \begin{aligned}
 R_{ijk\ell}&=\delta_{ik}\delta_{j\ell}-\delta_{i\ell}\delta_{jk}
              +h_{ik}h_{j\ell}-h_{i\ell}h_{jk},\\
 h_{ijk}&=h_{jik}=h_{ikj}.
 \end{aligned}
\]
The Ricci commutation formula gives
\[
 h_{ijk\ell}-h_{ij\ell k}
 =\sum_{m=1}^n\bigl(h_{mj}R_{k\ell mi}+h_{im}R_{k\ell mj}\bigr).
\]

Denote the principal curvatures by $\lambda_1\le\cdots\le\lambda_n$. At any fixed point of $M$, choose the frame so that $h_{ij}=\lambda_i\delta_{ij}$. Then
\begin{equation}\label{eq:commute}
 \begin{aligned}
 h_{iijj}-h_{jjii}
 &=h_{ijij}-h_{ijji}=(\lambda_i-\lambda_j)R_{ijij}\\
 &=(\lambda_i-\lambda_j)(1+\lambda_i\lambda_j).
 \end{aligned}
\end{equation}
The matrix of $A$ in an orthonormal frame is $(h_{ij})$. For each positive integer $k$, we write
\[
 f_k=\tr(A^k)=\sum_{i=1}^n\lambda_i^k.
\]
Then $f_1=0$ by minimality and $f_2=S=|h|^2$. For each $i$, summing the Gauss equation $R_{ijij}=1+\lambda_i\lambda_j$ over $j\ne i$ with weights $1$, $\lambda_j$ and $\lambda_j^2$, respectively, gives
\begin{equation}\label{eq:curvature-sums}
 \begin{aligned}
 \sum_{j\ne i}(1+\lambda_i\lambda_j)
 &=\operatorname{Ric}_g(e_i,e_i)=n-1-\lambda_i^2,\\
 \sum_{j\ne i}(1+\lambda_i\lambda_j)\lambda_j
 &=\lambda_i(S-1-\lambda_i^2),\\
 \sum_{j\ne i}(1+\lambda_i\lambda_j)\lambda_j^2
 &=S+\lambda_i f_3-(1+\lambda_i^2)\lambda_i^2.
 \end{aligned}
\end{equation}

For a unit tangent vector $T$, define the Jacobi operator $R_T$ by $R_TV=R(V,T)T$. The Gauss equation gives
\[
 \langle R_T V,W\rangle
 =\langle V,W\rangle-\langle V,T\rangle\langle W,T\rangle
  +h(T,T)h(V,W)-h(V,T)h(W,T).
\]
For any polynomial $w$, taking $V=W=e_j$ in a principal frame and summing over $j$ with weights $w(\lambda_j)$ gives
\begin{equation}\label{eq:curvature-T}
 \tr\bigl(R_Tw(A)\bigr)=\sum_{i=1}^n\langle T,e_i\rangle^2
 \sum_{j\ne i}(1+\lambda_i\lambda_j)w(\lambda_j).
\end{equation}
In particular, taking $w\equiv1$ and using \eqref{eq:curvature-sums} gives
\begin{equation}\label{eq:ricci-T}
 \operatorname{Ric}_g(T,T)=n-1-\sum_{i=1}^n\lambda_i^2\langle T,e_i\rangle^2.
\end{equation}

Let $\gamma:[0,\ell]\to M$ be a unit-speed geodesic with $T=\dot\gamma$, and let $I$ be its index form. Put $\phi(s)=\sin\left(\frac{\pi s}{\ell}\right)$. For any smooth vector field $V$ perpendicular to $T$ along $\gamma$, the second variation formula~\cite{milnor} and integration by parts give
\begin{equation}\label{eq:index}
 \begin{aligned}
 I(\phi V,\phi V)
 &=\int_0^\ell\left(|\nabla_T(\phi V)|^2-\phi^2\langle R_T V,V\rangle\right)\,ds\\
 &=\int_0^\ell\phi^2\left(\frac{\pi^2}{\ell^2}|V|^2+|\nabla_T V|^2-\langle R_T V,V\rangle\right)\,ds.
 \end{aligned}
\end{equation}
If $\gamma$ is minimizing, then $I(\phi V,\phi V)\ge0$ since $\phi(0)=\phi(\ell)=0$.

In what follows we assume that $S$ and $f_3$ are constant and $n<S\le2n$. Unless otherwise specified, we choose $\nu$ so that $f_3\ge0$.

With $\Delta=\tr_g\nabla^2$, Simons' identity~\cite{simons} gives
\[
 \Delta h=(n-S)h,\qquad
 \frac{1}{2}\Delta S=|\nabla h|^2+S(n-S).
\]
It follows that
\[
 \sum_{i,j,k}h_{ijk}^2=|\nabla h|^2=S(S-n).
\]
In any orthonormal frame, grouping the terms according to the number of indices equal to $n$ and using the symmetry of $h_{ijk}$ gives
\begin{equation}\label{eq:gradient-slice}
 3\sum_{i=1}^n\sum_{j=1}^{n-1}h_{ijn}^2
 =S(S-n)-h_{nnn}^2-\sum_{i,j,k=1}^{n-1}h_{ijk}^2\le S(S-n).
\end{equation}

The normalized principal curvatures $x_i=\frac{\lambda_i}{\sqrt S}$ satisfy
\[
 \sum_i x_i=0,\qquad \sum_i x_i^2=1,\qquad
 \sum_i x_i^3=\frac{f_3}{S^{3/2}},\qquad \sum_i x_i^4=\frac{f_4}{S^2}.
\]
For each nonnegative integer $d$, differentiating $f_{d+1}=\tr(A^{d+1})$ in a principal frame gives
\begin{equation}\label{eq:trace-derivative}
 \frac{e_k(f_{d+1})}{(d+1)S^{d/2}}=\sum_{i=1}^n x_i^d h_{iik}.
\end{equation}
Set
\[
 F=\sum_i\left(x_i^2-\frac{f_3}{S^{3/2}}x_i-\frac{1}{n}\right)^2
   =\frac{f_4}{S^2}-\frac{f_3^2}{S^3}-\frac{1}{n}\ge0.
\]
In a principal frame, the identities in~\cite{cwy,guan} take the form
\[
 \begin{aligned}
 \sum_{i,j,k}x_i h_{ijk}^2&=\frac{(S-n)f_3}{2\sqrt S},\\
 \sum_{i,j,k}(x_i^2-2x_ix_j)h_{ijk}^2&=\frac{S(S-n)}{n}+S^2F.
 \end{aligned}
\]
Summing cyclically in $i,j,k$ and using the symmetry of $h_{ijk}$, we find
\begin{equation}\label{eq:mom}
 \begin{aligned}
 \frac{3f_3}{2S^{3/2}}
   &=\frac{1}{S(S-n)}\sum_{i,j,k}(x_i+x_j+x_k)h_{ijk}^2,\\
 \frac{3}{n}+\frac{3SF}{S-n}
   &=\frac{1}{S(S-n)}\sum_{i,j,k}\left[2(x_i^2+x_j^2+x_k^2)-(x_i+x_j+x_k)^2\right]h_{ijk}^2.
 \end{aligned}
\end{equation}

Fix $i$ and let $j\ne i$. Applying the Cauchy--Schwarz inequality to $\sum_{k\ne i}x_k=-x_i$ and $\sum_{k\ne i,j}x_k=-x_i-x_j$, we obtain
\begin{equation}\label{eq:principal-bounds}
 x_i^2\le\frac{n-1}{n},\qquad
 x_i^2+x_j^2+\frac{(x_i+x_j)^2}{n-2}\le1.
\end{equation}
Since $x_n>0$ and
\[
 x_n-\frac{1}{n x_n}-\frac{f_3}{S^{3/2}}
 =\sum_i(x_n-x_i)\left(x_i+\frac{1}{n x_n}\right)^2\ge0,
\]
we obtain
\begin{equation}\label{eq:cubic-maximum}
 \frac{f_3}{S^{3/2}}\le x_n-\frac{1}{n x_n}\le\frac{n-2}{\sqrt{n(n-1)}}.
\end{equation}
Reversing the unit normal gives the sharp bound $\frac{|f_3|}{S^{3/2}}\le\frac{n-2}{\sqrt{n(n-1)}}$~\cite{dalen}.

We also use Dal\'en's inequality~\cite{dalen} for the fourth moment. Since $\sum_{j<n}\left(x_j+\frac{x_n}{n-1}\right)=0$, we have
\[
 \sum_{j=1}^{n-1}\left(x_j+\frac{x_n}{n-1}\right)^4
 \le\left(\frac{n-1}{n-2}-\frac{3}{n-1}\right)
 \left(1-\frac{n x_n^2}{n-1}\right)^2 .
\]
Define the function $\mathcal{R}$ by
\[
 \mathcal{R}(z,t)=\frac{2nz^4}{n-2}
 -\frac{2(n^2-4n+6)z^2}{(n-1)(n-2)}
 -\frac{4zt}{n-1}+\frac{n^2-5n+7}{(n-1)(n-2)}.
\]
Then, by expanding the left-hand side of Dal\'en's inequality, we have
\begin{equation}\label{eq:middle-fourth}
 \frac{f_4}{S^2}\le\mathcal{R}\left(x_n,\frac{f_3}{S^{3/2}}\right).
\end{equation}

Suppose that $x_i$ is a simple eigenvalue of $\frac{A}{\sqrt S}$ at a point $p$. Then $x_i$ is smooth near $p$. Differentiating the eigenvalue equation along the geodesic through $p$ with initial velocity $e_j$, we obtain
\begin{equation}\label{eq:eigen-hessian}
 e_j(x_i)=\frac{h_{iij}}{\sqrt S},\qquad
 (\nabla^2 x_i)(e_j,e_j)=\frac{h_{iijj}}{\sqrt S}
  +\frac{2}{S}\sum_{k\ne i}\frac{h_{ijk}^2}{x_i-x_k}.
\end{equation}

Suppose that $x_n$ attains a local maximum at $p$, with no restriction on its multiplicity. Along any geodesic through $p$, let $W$ be the parallel translate of a unit eigenvector corresponding to $x_n(p)$. The inequality $h(W,W)\le\sqrt S\,x_n$, with equality at $p$, implies $(h(W,W))'(0)=0$. When $x_i=x_j=x_n$, polarization and the Codazzi equation give $h_{ijk}=0$ for every $k$.
Along the geodesic with initial velocity $e_i$, choose a unit vector field $V$ satisfying
\[
 V(0)=e_n,\qquad
 V'(0)=\frac{1}{\sqrt S}\sum_{x_j<x_n}\frac{h_{ijn}}{x_n-x_j}\,e_j,
\]
where primes denote covariant derivatives along the geodesic. Using $\langle V''(0),e_n\rangle=-|V'(0)|^2$, we obtain
\[
 \begin{aligned}
 0\ge (h(V,V))''(0)
 &=h_{nnii}+4\sum_j h_{ijn}\langle V'(0),e_j\rangle
   -2\sqrt S\sum_j(x_n-x_j)\langle V'(0),e_j\rangle^2\\
 &=h_{nnii}+\frac{2}{\sqrt S}\sum_{x_j<x_n}\frac{h_{ijn}^2}{x_n-x_j}.
 \end{aligned}
\]

Differentiating $f_1,f_2,f_3$ twice in the direction $e_n$, we obtain, for any polynomial $w$ of degree at most two,
\[
 \frac{1}{S^{3/2}}\sum_i w(x_i)h_{iinn}
 =-\frac{1}{S^2}\sum_{i,j}w'(x_i)h_{ijn}^2.
\]
In particular, if $w(x)=x^2+w'(0)x+w(0)$ and $w(x_i)\ge0$ for all $i$, then
\[
 \begin{aligned}
 0&\ge\frac{1}{x_n S^{3/2}}\sum_i w(x_i)
 \left(h_{nnii}+\frac{2}{\sqrt S}\sum_{x_j<x_n}\frac{h_{ijn}^2}{x_n-x_j}\right)\\
 &=\frac{1}{x_n S^{3/2}}\sum_i w(x_i)(h_{nnii}-h_{iinn})
 +\frac{1}{x_n S^2}\sum_{x_i,x_j<x_n}
 \left(\frac{2w(x_i)}{x_n-x_j}-w'(x_i)\right)h_{ijn}^2.
 \end{aligned}
\]
The commutation formula \eqref{eq:commute} yields
\[
 \begin{aligned}
 &\frac{1}{x_n S^{3/2}}\sum_i w(x_i)(h_{nnii}-h_{iinn})\\
 &=\frac{1}{x_n}\sum_i w(x_i)(x_n-x_i)\left(\frac{1}{S}+x_n x_i\right)\\
 &=\left(x_n-\frac{f_3}{S^{3/2}}-\frac{1}{S x_n}\right)
 \left(\frac{f_3}{S^{3/2}}+w'(0)\right)-\frac{S-n}{S}\left(\frac{1}{n}+w(0)\right)-F.
 \end{aligned}
\]
Interchanging $i$ and $j$ in the double sum and taking the average, we obtain
\begin{equation}\label{eq:maximum-hessian}
 \begin{aligned}
 0\ge{}&\left(x_n-\frac{f_3}{S^{3/2}}-\frac{1}{S x_n}\right)\left(\frac{f_3}{S^{3/2}}+w'(0)\right)
       -\frac{S-n}{S}\left(\frac{1}{n}+w(0)\right)-F\\
 &+\frac{1}{x_n S^2}\sum_{x_i,x_j<x_n}
 \left(\frac{w(x_i)}{x_n-x_j}+\frac{w(x_j)}{x_n-x_i}-x_i-x_j-w'(0)\right)h_{ijn}^2 .
 \end{aligned}
\end{equation}

Put
\[
 U_{ijk\ell}
 =\frac{h_{ijk\ell}+h_{\ell ijk}+h_{k\ell ij}+h_{jk\ell i}}{4(S-n)\sqrt S}.
\]
The Codazzi equation implies that $h_{ijk\ell}$ is symmetric in its first three indices, so $U$ is fully symmetric. The norm identity in~\cite{cwy,ge} reads
\begin{equation}\label{eq:U-norm}
 |U|^2=\frac{S-2n}{S-n}+\frac{3S^2F}{2(S-n)^2}+\frac{3}{2n}.
\end{equation}
By minimality, $\sum_k h_{kkij}=0$. Using the Codazzi equation and Simons' identity, we obtain
\begin{equation}\label{eq:U-sum}
 \sum_k U_{ijkk}
 =\frac{(\Delta h)_{ij}}{2(S-n)\sqrt S}
 =-\frac{h_{ij}}{2\sqrt S}.
\end{equation}
In a principal frame, differentiating $S$ twice in the direction $e_j$ gives $\sum_i\lambda_i h_{iijj}=-\sum_{i,k}h_{ikj}^2$. Multiplying by $x_j$, summing over $j$ and using \eqref{eq:mom}, we obtain
\begin{equation}\label{eq:U-weighted}
 \sum_{i,j}x_ix_j U_{iijj}
 =\frac{1}{S(S-n)}\sum_{i,j}\lambda_i x_j h_{iijj}
 =-\frac{1}{S(S-n)}\sum_{i,j,k}x_j h_{ikj}^2
 =-\frac{f_3}{2S^{3/2}}.
\end{equation}

For symmetric $4$-tensors $V$ and $W$, define
\[
 [V,W]=\sum_{i,j,k,\ell}\left(
 \frac{n+4}{n}V_{ijk\ell}W_{ijk\ell}
 -\frac{6}{n}V_{ijkk}W_{ij\ell\ell}
 +\frac{3}{n(n+2)}V_{iijj}W_{kk\ell\ell}\right).
\]
From Guan~\cite{guan}, we see that $[V,W]$ is $\frac{n+4}{n}$ times the inner product of their trace-free parts.

In a principal frame, define two symmetric tensors by
\[
 E=\theta_n^{\otimes4},\qquad
 D_{ijk\ell}=\frac{h_{ij}h_{k\ell}+h_{ik}h_{j\ell}+h_{i\ell}h_{jk}}{3S}.
\]
Then $\langle U,E\rangle=U_{nnnn}$ and $\langle U,D\rangle=\sum_{i,j}x_ix_j U_{iijj}$. By minimality,
\[
 \sum_k E_{ijkk}=\delta_{in}\delta_{jn},\qquad
 \sum_k D_{ijkk}=\frac{2}{3S}\sum_k h_{ik}h_{kj}=\frac{2}{3}x_i^2\delta_{ij}.
\]
Substituting these identities and \eqref{eq:U-sum}--\eqref{eq:U-weighted} into the definition of $[V,W]$, we obtain
\begin{equation}\label{eq:tensor-pairings}
 \begin{aligned}
 {}[U,E]=\frac{n+4}{n}U_{nnnn}+\frac{3x_n}{n},&\qquad
 [U,U]=\frac{n+4}{n}|U|^2-\frac{3}{2n},\\
 {}[D,E]=x_n^2+\frac{2}{n(n+2)},&\qquad
 [D,D]=\frac{n^2+6n+12}{3n(n+2)}+\frac{2f_4}{3S^2},\\
 {}[U,D]=-\frac{f_3}{2S^{3/2}},&\qquad
 [E,E]=\frac{n^2-1}{n(n+2)}.
 \end{aligned}
\end{equation}

We shall use the following special case of the pointed compactness lemma of Li--Xu~\cite{lixu}.
\begin{lemma}\label{lem:limit}
Let $X:M^n\to\mathbb S^{n+1}(1)$ be a complete minimal immersion with $n\ge4$. Suppose that $S$ and $f_3$ are constant and that $n<S\le2n$. Then for any sequence $\{p_j\}$ in $M$, a subsequence of $(M,X,p_j)$ converges smoothly on compact sets to a complete pointed minimal immersion with the same values of $S$ and $f_3$. If a continuous function of the principal curvatures tends to its supremum or infimum along $\{p_j\}$, it attains this value at the base point of the limit.
\end{lemma}

\begin{lemma}\label{lem:F}
Let $X:M^n\to\mathbb S^{n+1}(1)$ be a complete minimal immersion with $n\ge4$. Suppose that $S$ and $f_3$ are constant and that $n<S\le2n$. Then $F$ satisfies
\begin{equation}\label{eq:F}
 0\le F\le\frac{S-n}{4n-S}\left(\frac{1}{n}+\frac{f_3^2}{4S^3}\right)
       \le\frac{1}{2n}+\frac{f_3^2}{8S^3}.
\end{equation}
Moreover, $|U|^2\le6F+\frac{3}{2n}$. At any local maximum of $F$, the weighted sum satisfies
\begin{equation}\label{eq:triple-bound}
 \frac{1}{S(S-n)}\sum_{i,j,k}
 \bigl[x_i^2+x_j^2+x_k^2+(x_i+x_j+x_k)^2\bigr]h_{ijk}^2
 \le\frac{3}{n}+\frac{15f_3^2}{4S^3}.
\end{equation}
\end{lemma}
\begin{proof}
At any local maximum of $F$, $\Delta(S^2F)\le0$. From Ge--Tan--Yan--Zhang~\cite{ge} we obtain
\[
 \frac{5}{3S(S-n)}\sum_{i,j,k}
 \left(x_i+x_j+x_k-\frac{3f_3}{2S^{3/2}}\right)^2h_{ijk}^2
 +\frac{4n-S}{S-n}F
 \le\frac{1}{n}+\frac{f_3^2}{4S^3}.
\]
Applying this estimate at the base point of a limit realizing $\sup_M F$ as in Lemma~\ref{lem:limit} and using $S\le2n$, we obtain \eqref{eq:F}. At any local maximum of $F$, \eqref{eq:mom} and the preceding bounds yield
\[
 \begin{aligned}
 &\frac{1}{S(S-n)}\sum_{i,j,k}
 \left[x_i^2+x_j^2+x_k^2+(x_i+x_j+x_k)^2\right]h_{ijk}^2\\
 &=\frac{3}{2}\left(\frac{1}{n}+\frac{SF}{S-n}\right)
 +\frac{27f_3^2}{8S^3}
 +\frac{3}{2S(S-n)}\sum_{i,j,k}
 \left(x_i+x_j+x_k-\frac{3f_3}{2S^{3/2}}\right)^2h_{ijk}^2\\
 &\le\frac{12}{5n}+\frac{18f_3^2}{5S^3}
 +\frac{6(2S-3n)}{5(S-n)}F
 \le\frac{3}{n}+\frac{15f_3^2}{4S^3}.
 \end{aligned}
\]

On the other hand, it follows from \eqref{eq:cubic-maximum} and \eqref{eq:F} that
\[
 \frac{3SF}{S-n}
 \le\frac{3S}{4n-S}\left(\frac{1}{n}+\frac{f_3^2}{4S^3}\right)
 \le3\left(\frac{1}{n}+\frac{(n-2)^2}{4n(n-1)}\right)
 =\frac{3n}{4(n-1)}\le1.
\]
Since $3S-2n\le2S$, we obtain from \eqref{eq:U-norm}
\[
 6F+\frac{3}{2n}-|U|^2
 =\frac{2n-S}{S-n}\left(1-\frac{3S-2n}{2S}\,\frac{3SF}{S-n}\right)\ge0. \qedhere
\]
\end{proof}

Finally, to check polynomial inequalities for $n\ge N$ in Sections~\ref{sec:spectrum} and~\ref{sec:compact}, we expand in powers of $n-N$. By the binomial theorem,
\begin{equation}\label{eq:binomial}
 \sum_{j=0}^d p_jn^j=\sum_{i=0}^d\left(\sum_{j=i}^d\binom{j}{i}N^{j-i}p_j\right)(n-N)^i.
\end{equation}
Thus a positive constant term and nonnegative coefficients of all higher powers suffice for positivity on $[N,\infty)$.

\section{Spectral estimates}\label{sec:spectrum}

In this section we estimate $|f_3|$ in every dimension $n\ge4$. For $n\ge5$, we also obtain a uniform bound for the normalized principal curvatures. We begin with a quartic inequality derived from \eqref{eq:maximum-hessian}.

\begin{lemma}\label{lem:extreme-quartic}
Let $X:M^n\to\mathbb S^{n+1}(1)$ be a complete minimal immersion with $n\ge4$. Suppose that $S$ and $f_3$ are constant and that $n<S\le2n$. If $z=\inf_M x_1$ or $z=\sup_M x_n$, then
\begin{equation}\label{eq:extreme}
 \frac{47z^2f_3^2}{S^3}+\left(\frac{92}{n}-168z^2\right)\frac{zf_3}{S^{3/2}}
 +108z^4-\frac{192z^2}{n}+\frac{32}{n^2}\le0 .
\end{equation}
\end{lemma}
\begin{proof}
By Lemma~\ref{lem:limit}, we may work at the base point of a complete limit where $x_n=\sup_M x_n$. For any $\xi\in\mathbb R$, put
\[
 w(x)=(x-\xi)^2+\frac{(x_n-\xi)^2}{8}.
\]
For $x_i,x_j<x_n$, it follows from the Cauchy--Schwarz inequality that
\[
 \begin{aligned}
 \frac{w(x_i)}{x_n-x_j}+\frac{w(x_j)}{x_n-x_i}+2\xi-x_i-x_j&\ge\frac{(x_i+x_j-2\xi)^2+\frac{1}{2}(x_n-\xi)^2}{2x_n-x_i-x_j}+2\xi-x_i-x_j\\
 &=\frac{(2x_i+2x_j-x_n-3\xi)^2}{2(2x_n-x_i-x_j)}\ge0.
 \end{aligned}
\]
Substituting $w$ into \eqref{eq:maximum-hessian}, we obtain
\[
 F\ge\left(x_n-\frac{f_3}{S^{3/2}}-\frac{1}{S x_n}\right)\left(\frac{f_3}{S^{3/2}}-2\xi\right)
 -\frac{S-n}{S}\left(\frac{1}{n}+\xi^2+\frac{(x_n-\xi)^2}{8}\right).
\]
For fixed $x_n$ and $\frac{f_3}{S^{3/2}}$, the right-hand side is affine in $\frac{1}{S}$. To estimate its slope, we complete the square and use \eqref{eq:cubic-maximum} to obtain
\[
 \begin{aligned}
 &n\left(\frac{1}{n}+\xi^2+\frac{(x_n-\xi)^2}{8}\right)
 -\frac{1}{x_n}\left(\frac{f_3}{S^{3/2}}-2\xi\right)\\
 &=n\left(\xi+\frac{1}{n x_n}\right)^2+\frac{n(x_n-\xi)^2}{8}
 +\frac{1}{x_n}\left(x_n-\frac{f_3}{S^{3/2}}-\frac{1}{n x_n}\right)\ge0.
 \end{aligned}
\]
Since $\frac{1}{S}\ge\frac{1}{2n}$, it follows that
\[
 F\ge\left(x_n-\frac{f_3}{S^{3/2}}-\frac{1}{2n x_n}\right)\left(\frac{f_3}{S^{3/2}}-2\xi\right)
 -\frac{1}{2}\left(\frac{1}{n}+\xi^2+\frac{(x_n-\xi)^2}{8}\right).
\]
The right-hand side is a quadratic in $\xi$ and attains its maximum at
\[
 \xi=\frac{x_n}{9}-\frac{16}{9}\left(x_n-\frac{f_3}{S^{3/2}}-\frac{1}{2n x_n}\right).
\]
Taking this value of $\xi$ and using \eqref{eq:F}, we obtain \eqref{eq:extreme} for $z=\sup_M x_n$. Reversing the unit normal replaces $x_n$ and $f_3$ by $-x_1$ and $-f_3$, respectively. This proves \eqref{eq:extreme} for $z=\inf_M x_1$ as well.
\end{proof}

Define the function $\psi$ on $[0,\infty)$ by
\[
 \psi(y)=\frac{84y-46-6\sqrt{55y^2+36y+17}}{47}.
\]
For $z=\inf_M x_1$ or $z=\sup_M x_n$, solving the quadratic inequality \eqref{eq:extreme} for $\frac{nzf_3}{S^{3/2}}$ gives
\begin{equation}\label{eq:middle-root}
 \frac{nzf_3}{S^{3/2}}\ge\psi(nz^2).
\end{equation}
Since $55(55y^2+36y+17)=(55y+18)^2+611$, $\psi$ is concave on $[0,\infty)$ and
\[
 0<\frac{84-6\sqrt{55}}{47}<\psi'(y)\le\psi'(0)<\frac54.
\]

\begin{lemma}\label{lem:root-test}
Let $X:M^n\to\mathbb S^{n+1}(1)$ be a complete minimal immersion with $n\ge4$. Suppose that $S$ and $f_3$ are constant and that $n<S\le2n$. Then the following hold for every $b>0$.
\begin{enumerate}
\item\label{item:root-upper} If $\psi(nb^2)>\frac{nbf_3}{S^{3/2}}$, then $\sup_M x_n<b$.
\item\label{item:root-lower} If $\psi(nb^2)>-\frac{nbf_3}{S^{3/2}}$, then $\inf_M x_1>-b$.
\end{enumerate}
\end{lemma}
\begin{proof}
For $y>0$, differentiating $\psi$ gives
\[
 y\psi'(y)-\psi(y)=\frac{46}{47}+\frac{6(18y+17)}{47\sqrt{55y^2+36y+17}}>0.
\]
Since $\psi'(y)>0$, it follows that $2y\psi'(y)-\psi(y)>0$. Hence $\frac{\psi(y)}{\sqrt y}$ is strictly increasing. If $z=\sup_M x_n\ge b$, then \eqref{eq:middle-root} gives
\[
 \frac{f_3}{S^{3/2}}\ge\frac{\psi(nz^2)}{nz}\ge\frac{\psi(nb^2)}{nb},
\]
which proves \eqref{item:root-upper}. Reversing the unit normal gives \eqref{item:root-lower}. Since $\psi(2)>0$, taking $b=\sqrt{\frac{2}{n}}$ in \eqref{item:root-lower} yields $\inf_M x_1>-\sqrt{\frac{2}{n}}$ whenever $f_3\ge0$.
\end{proof}

\begin{lemma}\label{lem:Bprojection}
Let $X:M^n\to\mathbb S^{n+1}(1)$ be a complete minimal immersion with $n\ge4$. Suppose that $S$ and $f_3$ are constant and that $n<S\le2n$. Then the cubic trace satisfies
\[
 |f_3|<\left(\frac{18}{25}-\frac{2}{n}\right)S^{3/2}.
\]
\end{lemma}
\begin{proof}
Suppose to the contrary that $\frac{f_3}{S^{3/2}}\ge\frac{18}{25}-\frac{2}{n}$ for a suitable choice of unit normal. Lemma~\ref{lem:limit} provides a complete limit with $x_n=\inf_M x_n$ at the base point. We claim that $x_n>\frac{18}{25}-\frac{2}{3n}$. Otherwise $x_n<\frac34$, and \eqref{eq:cubic-maximum} gives
\[
 x_n\ge\frac{f_3}{S^{3/2}}+\frac{1}{nx_n}
 >\frac{18}{25}-\frac{2}{n}+\frac{4}{3n}
 =\frac{18}{25}-\frac{2}{3n},
\]
a contradiction. If $x_{n-1}=x_n$, the second inequality in \eqref{eq:principal-bounds} gives
\[
 2x_n^2+\frac{4x_n^2}{n-2}\le1,
\]
so that $x_n^2\le\frac12-\frac1n<\left(\frac{18}{25}-\frac{2}{3n}\right)^2$, again a contradiction. Thus $x_n$ is simple. At its minimum we have $h_{nni}=\sqrt S\,e_i(x_n)=0$ for all $i$. By \eqref{eq:eigen-hessian} and the Codazzi equation,
\begin{equation}\label{eq:U-sign}
 U_{nnnn}=\frac{(\nabla^2x_n)(e_n,e_n)}{S-n}\ge0 .
\end{equation}

Substituting \eqref{eq:U-sign} and the bound for $|U|^2$ from Lemma~\ref{lem:F} into \eqref{eq:tensor-pairings}, we obtain
\[
 [U,E]\ge\frac{3x_n}{n},\qquad
 [U,U]\le\frac{6(n+4)}{n}F+\frac{6}{n^2}.
\]
Since $[U,D]<0$ and $[D,E]>0$, adding $\lambda D$ to $U$ increases its pairing with $E$ and gives a negative linear term in $[U+\lambda D,U+\lambda D]$. For $\lambda>0$ we have $[U+\lambda D,E]\ge\frac{3x_n}{n}+\lambda[D,E]>0$. Thus the Cauchy--Schwarz inequality gives
\begin{equation}\label{eq:necessary}
 \frac{1}{[E,E]}\left(\frac{3x_n}{n}+\lambda[D,E]\right)^2
 \le [U,U]-\frac{\lambda f_3}{S^{3/2}}+\lambda^2[D,D].
\end{equation}

For $i=1,2$, it follows from the definition of $F$, \eqref{eq:middle-fourth} and \eqref{eq:F} that
\[
 F\le B_i\left(x_n,\frac{f_3}{S^{3/2}}\right),
\]
where $B_1(z,t)=\mathcal{R}(z,t)-t^2-\frac{1}{n}$ and $B_2(z,t)=\frac{1}{2n}+\frac{t^2}{8}$.

Take $\lambda=\frac74+\frac1n$ in \eqref{eq:necessary}. We use \eqref{eq:middle-fourth} to estimate $[D,D]$ and the two bounds for $F$ to estimate $[U,U]$. Moving all terms to the left and multiplying by $n(n^2-1)$, we obtain $H_i\left(x_n,\frac{f_3}{S^{3/2}}\right)\le0$ for $i=1,2$, where
\begin{equation}\label{eq:two-bounds}
 \begin{aligned}
 H_i(z,t)={}&(n\lambda z^2+3z)\big[(n+2)(n\lambda z^2+3z)+4\lambda\big]-\frac43\lambda^2(n-2)\\
 &-(n^2-1)\left[6(n+4)B_i(z,t)+\frac6n-n\lambda t
              +\frac{\lambda^2}{3}\big(n+4+2n\mathcal{R}(z,t)\big)\right].
 \end{aligned}
\end{equation}
Since $\frac{8\lambda^2}{3(n-1)}>\frac6n$, for $0<t\le z\le1$ we have
\[
 \frac{\partial_t H_1(z,t)}{n(n^2-1)}
 >\frac{\partial_t H_2(z,t)}{n(n^2-1)}
 =\lambda+\frac{8\lambda^2z}{3(n-1)}-\frac{3(n+4)t}{2n}
 \ge\lambda-\frac{3z}{2}>0.
\]
Our assumption and \eqref{eq:cubic-maximum} give $\frac{18}{25}-\frac{2}{n}\le\frac{f_3}{S^{3/2}}\le x_n<1$. Thus for $i=1,2$ we have
\[
 H_i\left(x_n,\frac{18}{25}-\frac{2}{n}\right)
 \le H_i\left(x_n,\frac{f_3}{S^{3/2}}\right)\le0.
\]

For each fixed $t>0$, the coefficients of $z,z^2,z^3$ in both quartics $H_i(z,t)$ are positive. The coefficient of $z^4$ in $H_2(z,t)$ is $-\frac{n^2\lambda^2(n^2+8)}{3(n-2)}$, and that in $H_1(z,t)$ is smaller. Hence $\frac{\partial_z H_i(z,t)}{z^2}$ is strictly decreasing for $z>0$, so the minimum of $H_i(z,t)$ on any closed subinterval of $(0,1]$ is attained at an endpoint.

The point $z=\frac{72n-26}{87n}$ divides the interval $\left[\frac{18}{25}-\frac{2}{3n},1\right]$ containing $x_n$ into two closed subintervals. With $i=1$ on the left subinterval and $i=2$ on the right, it suffices to prove that
\begin{equation}\label{eq:quartic-signs}
 H_i\left(z,\frac{18}{25}-\frac{2}{n}\right)>0.
\end{equation}
We check \eqref{eq:quartic-signs} at both endpoints of each subinterval. Substituting the expression for $\mathcal{R}$ into \eqref{eq:two-bounds} and multiplying each endpoint value by $n^4(n-2)$, we obtain a polynomial $p(n)=\sum_{j=0}^8 p_jn^j$ in each case. In all four expansions given by \eqref{eq:binomial} with $d=8$ and $N=4$, the coefficients of $(n-4)^i$ for $0\le i\le7$ exceed $3$, and the leading coefficient exceeds $\frac18$. Thus \eqref{eq:quartic-signs} holds for every $n\ge4$. At least one of the two quartics is therefore positive at $z=x_n$, a contradiction.
\end{proof}

We use the following comparison to bound the normalized principal curvatures and, in Section~\ref{sec:compact}, to estimate the geodesic index form.

\begin{lemma}\label{lem:affine-comparison}
Let $n\ge5$ and let $\psi$ be the function in \eqref{eq:middle-root}. On the interval
\begin{equation}\label{eq:comparison-interval}
 u_-\coloneqq\frac{(72n^2-65n+130)^2}{20n^4(59n^2-20n-300)}
 \le u\le\frac{59n^2-20n-300}{80n^2}\eqqcolon u_+,
\end{equation}
the affine function
\[
 L(u)=\frac{80n^3u-2(72n^2-65n+130)}{59n^3-164n^2-170n-260}
\]
satisfies
\begin{equation}\label{eq:psi-low}
 u_+L(u)^2\le u,\qquad
 \frac{\psi(nu)}{n}>\frac{3(33n^2-80n-175)}{160n^2}L(u).
\end{equation}
Equality holds in the first inequality at both endpoints.
\end{lemma}
\begin{proof}
Since $L(u)^2$ is convex and $\psi$ is concave, it suffices to check \eqref{eq:psi-low} at the two endpoints. By the definition of $\psi$, the second inequality is equivalent to
\[
 84n^2u-46n-\frac{141(33n^2-80n-175)}{160}L(u)
 >6n\sqrt{55n^2u^2+36nu+17}.
\]
To eliminate the square root, we subtract the square of the right-hand side from that of the left, obtaining
\[
 \mathcal D(u)=\left(84n^2u-46n-\frac{141(33n^2-80n-175)}{160}L(u)\right)^2-36n^2\left(55n^2u^2+36nu+17\right).
\]
Since $L(u_-)=-\sqrt{\frac{u_-}{u_+}}>-\frac3n$ and $L(u_+)=1$, equality holds in the first inequality of \eqref{eq:psi-low} at both endpoints.

Substitution shows that $n^4(59n^2-20n-300)^2\mathcal D(u_-)$ and $\mathcal D(u_+)$ are polynomials in $n$ of degrees $10$ and $4$, respectively. Expanding both in powers of $n-5$ by \eqref{eq:binomial} with $N=5$, we find that their leading coefficients, $\frac{4141969}{100}$ and $\frac{87561}{25600}$, are the smallest in their respective expansions. Hence $\mathcal D(u_\pm)>0$ for all real $n\ge5$.
At both endpoints the left-hand side of the inequality to be proved is positive for $n=5$ and cannot vanish for $n\ge5$. It therefore remains positive by continuity. Taking square roots proves \eqref{eq:psi-low}.
\end{proof}

\begin{lemma}\label{lem:Bweighted}
Let $X:M^n\to\mathbb S^{n+1}(1)$ be a complete minimal immersion with $n\ge5$. Suppose that $S$ and $f_3$ are constant and that $n<S\le2n$. Then the normalized principal curvatures satisfy
\begin{equation}\label{eq:spectral-square}
 \sup_M\max_{1\le i\le n}x_i^2<\frac{59n^2-20n-300}{80n^2}.
\end{equation}
\end{lemma}
\begin{proof}
Choose the unit normal so that $f_3\ge0$. Then Lemma~\ref{lem:root-test} gives $\inf_M x_1>-\sqrt{\frac{2}{n}}$. As $\frac{2}{n}<\frac{43}{80}\le u_+$, it remains to show that $(\sup_M x_n)^2<u_+$.

Suppose to the contrary that $(\sup_M x_n)^2\ge u_+$. By Lemma~\ref{lem:limit}, we work at the base point of a complete limit where $x_n=\sup_M x_n$. Applying Lemma~\ref{lem:affine-comparison} at $u_+$, where $L(u_+)=1$, and using \eqref{eq:middle-root} and the monotonicity of $\frac{\psi(y)}{\sqrt y}$, we obtain
\begin{equation}\label{eq:trace-at-maximum}
 \frac{f_3}{S^{3/2}}\ge\frac{\psi(nx_n^2)}{n x_n}
 \ge\frac{\psi(nu_+)}{n\sqrt{u_+}}
 >\frac{3(33n^2-80n-175)}{160n^2\sqrt{u_+}}.
\end{equation}
If $n\ge8$, we square the bounds in Lemma~\ref{lem:Bprojection} and \eqref{eq:trace-at-maximum}, clear denominators and apply \eqref{eq:binomial} with $N=8$ to obtain
\[
 0>\left(\frac{3(33n^2-80n-175)}{160}\right)^2
 -\frac{59n^2-20n-300}{80}\left(\frac{18n}{25}-2\right)^2>\frac{1}{2000}\sum_{j=0}^4(n-8)^j>0.
\]
It follows that $5\le n\le7$.

We next use the left endpoint to bound $x_1$ in terms of $x_n$. As shown in the proof of Lemma~\ref{lem:affine-comparison}, $-\frac{3}{n}<L(u_-)<0$. Equality in the first inequality of \eqref{eq:psi-low} gives
\[
 u_-=u_+L(u_-)^2<\frac{9u_+}{n^2}\le\frac{9x_n^2}{n^2}.
\]
Since $\psi$ is increasing and $x_n\ge\sqrt{u_+}$, the second inequality of \eqref{eq:psi-low} and \eqref{eq:trace-at-maximum} yield
\[
 \begin{aligned}
 \psi\left(\frac{9x_n^2}{n}\right)&>\psi(nu_-)
 >\frac{3(33n^2-80n-175)}{160n}L(u_-)\\
 &>-\frac{9(33n^2-80n-175)}{160n^2}
 >-\frac{3x_nf_3}{S^{3/2}}.
 \end{aligned}
\]
Taking $b=\frac{3x_n}{n}$ in Lemma~\ref{lem:root-test}\,\eqref{item:root-lower} gives $x_1>-\frac{3x_n}{n}$. Since $x_n^2\ge u_+\ge\frac{43}{80}>\frac12$, $x_n$ is simple. At its maximum we have $h_{nni}=0$ for all $i$. Put $y_i=\frac{x_i}{x_n}$. Fix $j<n$. Taking $i=n$ in the second inequality of \eqref{eq:principal-bounds} and dividing by $x_n^2$, we obtain
\[
 1+y_j^2+\frac{(1+y_j)^2}{n-2}
 \le\frac{1}{x_n^2}\le\frac{1}{u_+}.
\]
The function $1+t^2+\frac{(1+t)^2}{n-2}$ is increasing for $t\ge0$. For $n=5,6,7$, direct substitution shows that its value at $t=\frac{9}{20}-\frac{9}{80n}$ exceeds $\frac{1}{u_+}$. Together with the lower bound for $x_1$, this gives
\[
 -\frac{3}{n}<y_j<\frac{9}{20}-\frac{9}{80n}.
\]

The last term in \eqref{eq:maximum-hessian} involves only the components $h_{ijn}$. To apply \eqref{eq:mom}, we bound this term from below by a weighted sum of $h_{ijk}^2$ over all three indices. For this purpose, put
\[
 \begin{aligned}
 f(x)&=x^2+\frac{31}{40}x+\frac{7}{10},\\
 Q(x,y,z)&=x+y+z-1+\frac{43}{80}\big[2(x^2+y^2+z^2)-(x+y+z)^2\big].
 \end{aligned}
\]
Since $Q$ is convex in each variable, it attains its maximum on $\left[-\frac{3}{n},\frac{9}{20}-\frac{9}{80n}\right]^3$ at a vertex. By symmetry, it suffices to consider vertices of the form $(x,x,z)$. Now
\[
 Q(x,x,z)=\left(2-\frac{43}{20}z\right)x+z-1+\frac{43}{80}z^2
\]
is increasing in $x$ since $z<\frac{9}{20}$. We may therefore take $x=\frac{9}{20}-\frac{9}{80n}$. For $n=5,6,7$, substituting either endpoint for $z$ gives $Q(x,x,z)\le-\frac{1}{40000}$. Thus $Q(y_i,y_j,y_k)\le0$ for $i,j,k<n$.

We next show that for $y,z$ in the same interval,
\[
 \frac{f(y)}{1-z}+\frac{f(z)}{1-y}-\frac{31}{40}-y-z
 \ge Q(1,y,z).
\]
Combining the fractions and using $yz=(1-y)(1-z)+y+z-1$, we need only show that
\[
 \frac{(2-y-z)f(y+z-1)}{(1-y)(1-z)}+\frac{43}{20}(1-y)(1-z)
 \ge\frac{43}{80}(1-y-z)(5-y-z)+\frac{49}{40}-y-z.
\]
Since $f>0$, the square of the left-hand side is at least $\frac{43}{5}(2-y-z)f(y+z-1)$ by the arithmetic--geometric mean inequality. For $-\frac{6}{5}\le y+z\le1$, direct expansion gives
\[
 \begin{aligned}
 &12800\left\{\frac{43}{5}(2-y-z)f(y+z-1)
 -\left[\frac{43}{80}(1-y-z)(5-y-z)+\frac{49}{40}-y-z\right]^2\right\}\\
 &=\bigl[52-27(y+z)-2(y+z)^2\bigr]\bigl[43(y+z)+12\bigr]^2\\
 &+2\bigl[47(y+z)+10\bigr]^2+\bigl[270+43(y+z)\bigr](y+z)^2+22>0.
 \end{aligned}
\]
This proves the assertion.

In \eqref{eq:maximum-hessian}, take the weight $x_n^2f\left(\frac{x}{x_n}\right)$. Applying the preceding estimate with $y=y_i$ and $z=y_j$ to the last term gives
\[
 \begin{aligned}
 &\frac{1}{S^2}\sum_{i,j<n}
 \left(\frac{f(y_i)}{1-y_j}+\frac{f(y_j)}{1-y_i}-\frac{31}{40}-y_i-y_j\right)h_{ijn}^2\\
 &\ge\frac{1}{S^2}\sum_{i,j<n}Q(1,y_i,y_j)h_{ijn}^2
 \ge\frac{1}{3S^2}\sum_{i,j,k}Q(y_i,y_j,y_k)h_{ijk}^2,
 \end{aligned}
\]
where the last inequality follows by grouping the terms in the triple sum. Terms with no index equal to $n$ are nonpositive, and those with at least two indices equal to $n$ vanish since $h_{nni}=0$. When exactly one index equals $n$, each of its three positions gives the same double sum since $y_n=1$ and $h_{ijk}$ is symmetric. This explains the factor $\frac13$. Expanding $Q$ and using \eqref{eq:mom}, we find
\[
 \frac{x_n^2}{S(S-n)}\sum_{i,j,k}Q(y_i,y_j,y_k) h_{ijk}^2
 =\frac{3x_n f_3}{2S^{3/2}}-x_n^2+\frac{129}{80}\left(\frac{1}{n}+\frac{SF}{S-n}\right).
\]
Substituting these estimates into \eqref{eq:maximum-hessian} and multiplying by $\frac{S}{2(S-n)}$, we obtain
\[
 \begin{aligned}
 0\ge{}&\frac{S}{2(S-n)}
  \left(x_n-\frac{f_3}{S^{3/2}}-\frac{1}{S x_n}\right)
  \left(\frac{f_3}{S^{3/2}}+\frac{31x_n}{40}\right)
  -\frac{7x_n^2}{20}+\frac{f_3}{4x_nS^{3/2}}-\frac{1}{6}\\
 &-\frac{1}{2}\left(1-\frac{43}{80x_n^2}\right)\left(\frac{1}{n}+\frac{SF}{S-n}\right).
 \end{aligned}
\]
Since $n<S\le2n$, we have $\frac{S}{2(S-n)}\ge1$ and $\frac{S}{4n-S}\le1$. Together with \eqref{eq:cubic-maximum} and \eqref{eq:F}, respectively, these bounds yield
\[
 \begin{aligned}
 \frac{S}{2(S-n)}\left(x_n-\frac{f_3}{S^{3/2}}-\frac{1}{S x_n}\right)
 &=\frac{S}{2(S-n)}\left(x_n-\frac{f_3}{S^{3/2}}-\frac{1}{n x_n}\right)+\frac{1}{2n x_n}\\
 &\ge x_n-\frac{f_3}{S^{3/2}}-\frac{1}{2n x_n}
 \end{aligned}
\]
and
\[
 \frac{SF}{S-n}\le\frac{S}{4n-S}\left(\frac1n+\frac{f_3^2}{4S^3}\right)
 \le\frac1n+\frac{f_3^2}{4S^3}.
\]
The coefficient of $\frac{SF}{S-n}$ is nonpositive since $x_n^2\ge\frac{43}{80}$, so the second estimate gives
\[
 -\frac{1}{2}\left(1-\frac{43}{80x_n^2}\right)\left(\frac{1}{n}+\frac{SF}{S-n}\right)
 \ge-\left(1-\frac{43}{80x_n^2}\right)\left(\frac{1}{n}+\frac{f_3^2}{8S^3}\right).
\]
Substituting the two lower bounds, we conclude that $G\left(x_n,\frac{f_3}{S^{3/2}}\right)\le0$, where
\begin{equation}\label{eq:h-half}
 G(z,t)=\left(z-t-\frac{1}{2nz}\right)\left(t+\frac{31z}{40}\right)-\frac{7z^2}{20}+\frac{t}{4z}-\frac{1}{6}-\left(\frac{1}{n}+\frac{t^2}{8}\right)\left(1-\frac{43}{80z^2}\right).
\end{equation}

We now show that $G\left(x_n,\frac{f_3}{S^{3/2}}\right)>0$. Substituting $n=5,6,7$ in \eqref{eq:trace-at-maximum} and using Lemma~\ref{lem:Bprojection}, we obtain
\[
 \frac14<\frac{3(33n^2-80n-175)}{160n^2\sqrt{u_+}}
 <\frac{f_3}{S^{3/2}}<\frac{18}{25}-\frac2n.
\]
Since $x_n^2\ge\frac{43}{80}$ and $\frac7{10}<x_n<1$, for $t\ge\frac14$ we have
\[
 \begin{aligned}
 \partial_tG(x_n,t)
 &=\frac{9x_n}{40}+\frac{n-2}{4nx_n}-2t
   -\frac{t}{4}\left(1-\frac{43}{80x_n^2}\right)\\
 &\le\frac9{40}+\frac5{28}\cdot\frac{10}{7}-\frac12<0.
 \end{aligned}
\]
Thus it suffices to show that $G(x_n,t)>0$ for $t=\frac{18}{25}-\frac2n$. With $t$ fixed at this value, differentiating \eqref{eq:h-half} for $z>0$ gives
\[
 \begin{aligned}
 \partial_zG(z,t)&=\frac{17z}{20}+\frac{9t}{40}-\frac{(n-2)t}{4nz^2}
 -\frac{43}{40z^3}\left(\frac1n+\frac{t^2}{8}\right),\\
 \partial_{zz}G(z,t)&=\frac{17}{20}+\frac{(n-2)t}{2nz^3}
 +\frac{129}{40z^4}\left(\frac1n+\frac{t^2}{8}\right)>0.
 \end{aligned}
\]
Set $z=\frac{933}{1000}-\frac1n$. For $n=5,6,7$, direct substitution shows that $0<z<\sqrt{u_+}$ and
\[
 G(z,t)>\frac{1}{10000},\qquad \partial_zG(z,t)>\frac{1}{50}.
\]
Since $x_n\ge\sqrt{u_+}>z$, convexity gives
\[
 0\ge G\left(x_n,\frac{f_3}{S^{3/2}}\right)
 \ge G(x_n,t)\ge G(z,t)+(x_n-z)\partial_zG(z,t)>0,
\]
a contradiction.
\end{proof}

\section{Compactness and rigidity}\label{sec:compact}

We first prove compactness and then apply the rigidity theorems for closed minimal hypersurfaces to obtain the second gap and the classification at equality.

\begin{proof}[Proof of Theorem~\ref{thm:main}]
If necessary, we pass to the connected unit normal double cover of $M$. The lifted immersion is complete and has the same image, and compactness of the cover implies compactness of $M$. With a global unit normal, $f_3$ is real analytic~\cite{morrey}. Since $f_3$ is constant on a nonempty open set, it is constant everywhere. We choose the normal so that $f_3\ge0$.

For $n\le3$, the traces $\tr A=0$, $\tr(A^2)=S$ and $\tr(A^3)=f_3$ determine the characteristic polynomial of $A$. Hence the principal curvatures are constant. Since $S>n$, Cartan's classification~\cite{cartan} gives $n=3$, $S=6$ and local congruence to the minimal Cartan hypersurface in $\mathbb S^4(1)$. By analyticity and connectedness, the image lies in a fixed Cartan hypersurface. Since $M$ is complete, the immersion is a Riemannian covering of this hypersurface. Its universal cover, which is diffeomorphic to $\mathbb S^3$, also covers $M$. Thus $M$ is compact.

Suppose now that $n=4$. Since $4<S\le8$, Lemma~\ref{lem:Bprojection} gives $\frac{|f_3|}{S^{3/2}}<\frac{11}{50}<\frac{1}{\sqrt{15}}$. Hence, by the definition of $F$ and \eqref{eq:F},
\[
 \frac34+\frac{15f_3^2}{4S^3}<1,\qquad
 \frac{f_4}{S^2}\le\frac38+\frac{9f_3^2}{8S^3}<\frac12.
\]
We apply Lemma~\ref{lem:limit} to a maximizing sequence for $F$. At the base point of the resulting complete limit, $F$ attains $\sup_M F$. Since $\sum_{i,j,k}h_{ijk}^2=S(S-4)>0$, the first inequality above and \eqref{eq:triple-bound} imply that for some $i,j,k$ with $h_{ijk}\ne0$,
\[
 x_i^2+x_j^2+x_k^2+(x_i+x_j+x_k)^2<1.
\]
If $i,j,k$ were distinct, the remaining normalized principal curvature would be $-(x_i+x_j+x_k)$, so the left-hand side would equal $\sum_{\ell=1}^4 x_\ell^2=1$. Thus two indices must coincide. By symmetry we may assume $i=j$.

Since $f_1,f_2,f_3$ are constant and $f_4$ attains its maximum at the base point, it follows from \eqref{eq:trace-derivative} with $d=0,1,2,3$ that for every polynomial $p$ of degree at most three,
\[
 \sum_{r=1}^4 p(x_r)h_{rrk}=0.
\]
Taking $p(t)=\prod_{r\ne i}(t-x_r)$ gives $p(x_i)h_{iik}=0$. Since $h_{iik}\ne0$, we have $p(x_i)=0$. Hence $x_r=x_i$ for some $r\ne i$. The strict inequality above therefore also holds for $(i,r,k)$. Since $i\ne r$, we must have $k=i$ or $k=r$. In either case $x_k=x_i$, so the inequality reduces to $12x_i^2<1$.

Denote by $y,z$ the two normalized principal curvatures left after removing the entries with indices $i,r$. Then $y+z=-2x_i$ and $y^2+z^2=1-2x_i^2$. It follows that
\[
 \frac{f_4}{S^2}=2x_i^4+y^4+z^4
 =\frac12+2x_i^2(1-6x_i^2)\ge\frac12,
\]
contrary to the upper bound for $\frac{f_4}{S^2}$.

It remains to prove compactness for $n\ge5$. Let $\gamma:[0,\ell]\to M$ be a unit-speed minimizing geodesic and $T=\dot\gamma$. Along $\gamma$ choose parallel orthonormal vector fields $E_1,\ldots,E_{n-1}$ perpendicular to $T$. Put $E_n=T$. Along $\gamma$ we write $h_{ij}=h(E_i,E_j)$ and $h_{ijk}=(\nabla_{E_k}h)(E_i,E_j)$ in this parallel frame. In particular, $h_{ijn}=(\nabla_T h)(E_i,E_j)$.

We seek vector fields $V_r$ perpendicular to $T$ for which $\sum_r|V_r|^2$ is uniformly bounded and
\[
 \sum_r\bigl(\langle R_TV_r,V_r\rangle-|\nabla_TV_r|^2\bigr)
\]
has a positive lower bound independent of $\gamma$. Since $\gamma$ is minimizing, summing \eqref{eq:index} over these fields will then give a uniform upper bound for $\ell$.

For the parallel fields $E_1,\ldots,E_{n-1}$, this sum is $\operatorname{Ric}_g(T,T)$. In a principal frame $e_1,\ldots,e_n$, the first identity in \eqref{eq:curvature-sums} gives $\operatorname{Ric}_g(e_i,e_i)=n-1-\lambda_i^2$. When $S>n$, the estimate $\lambda_i^2\le\frac{n-1}{n}S$ in \eqref{eq:principal-bounds} does not ensure positivity.

To bring $f_3$ into the curvature term, we use a quadratic weight in \eqref{eq:curvature-T}. Indeed, the third sum in \eqref{eq:curvature-sums} contains $f_3$, while the second has opposite signs at $\lambda_1$ and $\lambda_n$ since $S-1-\lambda_i^2\ge\frac{S-n}{n}>0$. The linear coefficient of the weight thus allows us to balance the contributions from the two ends of the spectrum.

Since $\langle R_TV,V\rangle$ is quadratic in $V$, we choose constants $\alpha,\beta$ with $\alpha\ge\beta^2$ and write the weight as a sum of squares,
\[
 w(t)=t^2+2\sqrt S\,\beta t+S\alpha
     =(t+\sqrt S\,\beta)^2+S(\alpha-\beta^2).
\]
The first square is obtained from the coefficients $h_{ij}+\sqrt S\,\beta\delta_{ij}$ in the parallel frame. To account for the remainder $S(\alpha-\beta^2)$, we multiply $E_1,\ldots,E_{n-1}$ by its square root. Accordingly, we~take
\begin{equation}\label{eq:fields}
 \begin{aligned}
 V_i=\sum_{j=1}^{n-1}(h_{ij}+\sqrt S\,\beta\delta_{ij})E_j,&\qquad 1\le i\le n,\\
 V_{n+i}=\sqrt{S(\alpha-\beta^2)}\,E_i,&\qquad 1\le i\le n-1.
 \end{aligned}
\end{equation}
For $1\le j,k\le n-1$, \eqref{eq:fields} gives
\[
 \begin{aligned}
 \sum_{r=1}^{2n-1}\langle V_r,E_j\rangle\langle V_r,E_k\rangle
 &=\sum_{i=1}^n(h_{ij}+\sqrt S\,\beta\delta_{ij})
                (h_{ik}+\sqrt S\,\beta\delta_{ik})
   +S(\alpha-\beta^2)\delta_{jk}\\
 &=(A^2)_{jk}+2\sqrt S\,\beta h_{jk}+S\alpha\delta_{jk}.
 \end{aligned}
\]
Since $w(A)$ is positive semidefinite and $R_TT=0$, we obtain
\[
 \begin{aligned}
 \sum_{r=1}^{2n-1}|V_r|^2
 &=\tr w(A)-\langle w(A)T,T\rangle\le S(1+n\alpha),\\
 \sum_{r=1}^{2n-1}\langle R_TV_r,V_r\rangle
 &=\tr\bigl(R_Tw(A)\bigr).
 \end{aligned}
\]
The terms involving $\alpha$ and $\beta$ in \eqref{eq:fields} are parallel along $\gamma$. We can therefore vary the weight in the curvature term without changing the covariant derivatives of the fields. In fact,
\[
 \begin{aligned}
 \nabla_TV_i=\sum_{j=1}^{n-1}h_{ijn}E_j,&\qquad 1\le i\le n,\\
 \nabla_TV_{n+i}=0,&\qquad 1\le i\le n-1.
 \end{aligned}
\]
Thus \eqref{eq:gradient-slice} gives
\[
 \sum_{r=1}^{2n-1}|\nabla_TV_r|^2
 =\sum_{i=1}^n\sum_{j=1}^{n-1}h_{ijn}^2\le\frac{S(S-n)}{3}.
\]

To evaluate the inner sum in \eqref{eq:curvature-T}, we combine the three identities in \eqref{eq:curvature-sums} with coefficients $S\alpha$, $2\sqrt S\,\beta$ and $1$, respectively. Dividing by $S^2$ and using $\lambda_i=\sqrt S\,x_i$, we obtain
\[
 \frac{1}{S^2}\sum_{j\ne i}(1+\lambda_i\lambda_j)w(\lambda_j)=\alpha\left(\frac{n-1}{S}-x_i^2\right)
   +2\beta x_i\left(1-\frac{1}{S}-x_i^2\right)+\frac{1-x_i^2}{S}+\frac{x_i f_3}{S^{3/2}}-x_i^4.
\]
Put
\begin{equation}\label{eq:polyP}
 P(z)=\alpha\left(\frac{n-1}{2n}-z^2\right)
      +2\beta z\left(1-\frac{1}{2n}-z^2\right)
      +\frac{1-z^2}{2n}+\frac{zf_3}{S^{3/2}}-z^4-\frac{1}{6}.
\end{equation}
Since $\alpha\ge\beta^2$ and $x_i^2\le\frac{n-1}{n}$, completing the square gives
\[
 (n-1)\alpha+1-x_i^2-2\beta x_i
 \ge(n-1)\left(\beta-\frac{x_i}{n-1}\right)^2+1-\frac{nx_i^2}{n-1}\ge0.
\]
Combining these estimates with the trace formula \eqref{eq:curvature-T} and using $S\le2n$, we obtain
\[
 \begin{aligned}
 &\sum_{r=1}^{2n-1}\bigl(\langle R_TV_r,V_r\rangle-|\nabla_TV_r|^2\bigr)\\
 &\ge S^2\sum_{i=1}^n\langle T,e_i\rangle^2
 \left[P(x_i)+\left(\frac{1}{S}-\frac{1}{2n}\right)
 \left((n-1)\alpha+1-x_i^2-2\beta x_i+\frac{n}{3}\right)\right]\\
 &\ge S^2\sum_{i=1}^n\langle T,e_i\rangle^2P(x_i).
 \end{aligned}
\]
Since $\gamma$ is minimizing, summing \eqref{eq:index} over $V_1,\ldots,V_{2n-1}$ gives
\[
 0\le\int_0^\ell\sin^2\left(\frac{\pi s}{\ell}\right)
 \left[\frac{\pi^2 S}{\ell^2}(1+n\alpha)
       -S^2\sum_{i=1}^n\langle T,e_i\rangle^2 P(x_i)\right]\,ds.
\]
Consequently,
\begin{equation}\label{eq:length-bound}
 S\ell^2\inf_{p\in M}\min_{1\le i\le n}P(x_i(p))\le\pi^2(1+n\alpha).
\end{equation}

It remains to choose $\alpha$ and $\beta$ so that $P$ has a uniform positive lower bound on the range of the normalized principal curvatures. As $z^2$ increases from $u_-$ to $u_+$ in \eqref{eq:comparison-interval}, the coefficient $\frac{n-1}{2n}-z^2$ of $\alpha$ in \eqref{eq:polyP} changes sign from positive to negative. We choose $\sqrt{\frac{\alpha}{u_+}}=\frac{7n+15}{8n-29}$ so that the resulting quadratic lower bound for $P(z)$ exceeds $\frac{1}{400}$ at both endpoints.

For $z\in\{\inf_M x_1,\sup_M x_n\}$ with $z^2\in[u_-,u_+]$, the first inequality in \eqref{eq:psi-low} gives $\sqrt\alpha\,|z|\ge\sqrt{\alpha u_+}\,|L(z^2)|$. We rescale the estimate for $\frac{zf_3}{S^{3/2}}$ from \eqref{eq:middle-root} and \eqref{eq:psi-low} so that $L(z^2)$ has the same coefficient $\sqrt{\alpha u_+}$. To ensure $\beta^2\le\alpha$, we take $\beta$ to be the smaller of the resulting coefficient of $z$ and $\sqrt\alpha$. Thus
\begin{equation}\label{eq:field-scale}
 \begin{aligned}
 \alpha&=\frac{59n^2-20n-300}{80n^2}\left(\frac{7n+15}{8n-29}\right)^2,\\
 \beta&=\min\left\{\sqrt\alpha,
 \frac{160n^2\alpha(8n-29)}{3(7n+15)(33n^2-80n-175)}\frac{f_3}{S^{3/2}}\right\}.
 \end{aligned}
\end{equation}
Then $0\le\beta\le\sqrt\alpha$. For $n\ge5$, $\frac{59n^2-20n-300}{80n^2}\ge\frac{59}{80}-\frac{1}{n}$ and $\frac{7n+15}{8n-29}\ge\frac{7}{8}\left(1+\frac{2}{n}\right)$. Thus
\[
 \alpha\ge\frac{49}{64}\left(1+\frac{4}{n}\right)\left(\frac{59}{80}-\frac{1}{n}\right)
 \ge\frac{49}{64}\cdot\frac{59}{80}>\frac{9}{16}.
\]
We claim that
\begin{equation}\label{eq:middle-index}
 \inf_{p\in M}\min_{1\le i\le n}P(x_i(p))>\frac{1}{400}.
\end{equation}
The polynomial $P$ in \eqref{eq:polyP} is concave on $[0,\infty)$. For $0\le s\le\sqrt{\frac{n-1}{n}}$, differentiation gives
\[
 P'(-s)=2s\left((\beta-s)^2+s^2+\alpha-\beta^2+\frac{1}{2n}\right)
          +2\beta\left(1-\frac{1}{2n}-s^2\right)+\frac{f_3}{S^{3/2}}\ge0.
\]
It therefore suffices to estimate $P(z)$ for $z=\inf_M x_1$ and $z=\sup_M x_n$. In both cases, \eqref{eq:spectral-square} gives $0\le z^2<u_+<1-\frac{1}{2n}$, so the coefficient of $\beta z$ in \eqref{eq:polyP} is positive.

Suppose first that $u_-\le z^2<u_+$. Combining \eqref{eq:middle-root} with the second inequality in \eqref{eq:psi-low}, we find
\[
 \frac{zf_3}{S^{3/2}}\ge \frac{\psi(nz^2)}{n}>
 \frac{3(33n^2-80n-175)}{160n^2}L(z^2).
\]
Since $\sqrt{\alpha u_+}=\frac{\alpha(8n-29)}{7n+15}$ by \eqref{eq:field-scale}, the preceding estimate and the first inequality of \eqref{eq:psi-low} give
\[
 \begin{aligned}
 \frac{160n^2\alpha(8n-29)}{3(7n+15)(33n^2-80n-175)}\frac{zf_3}{S^{3/2}}
 &\ge\frac{\alpha(8n-29)}{7n+15}L(z^2),\\
 \sqrt\alpha\,|z|&\ge\frac{\alpha(8n-29)}{7n+15}|L(z^2)|.
 \end{aligned}
\]
When $z<0$, multiplication by $z$ reverses the order of the two terms in \eqref{eq:field-scale}, so the first inequality suffices. When $z\ge0$, both terms have the same lower bound after multiplication by $z$. In either case,
\[
 \beta z\ge\frac{\alpha(8n-29)}{7n+15}L(z^2).
\]
Define the function $H$ on $[u_-,u_+]$ by
\[
 \begin{aligned}
 H(u)={}&\alpha\left(\frac{n-1}{2n}-u\right)
 +\frac{1-u}{2n}-u^2-\frac{1}{6}\\
 &+\left[\frac{3(33n^2-80n-175)}{160n^2}
 +\frac{2\alpha(8n-29)}{7n+15}\left(1-\frac{1}{2n}-u\right)\right]L(u).
 \end{aligned}
\]
Substituting the lower bounds for $\frac{zf_3}{S^{3/2}}$ and $\beta z$ into \eqref{eq:polyP}, we obtain
\begin{equation}\label{eq:index-quadratic}
 P(z)\ge H(z^2).
\end{equation}
Since $L$ is affine and increasing, $H$ is a concave quadratic in $u$. With $\alpha$ given by \eqref{eq:field-scale}, we apply \eqref{eq:binomial} with $N=5$ at $u=u_-$ and $u=u_+$ to obtain
\[
 \begin{aligned}
 n^8(8n-29)^2(59n^2-20n-300)^2
 \left(H(u_-)-\frac{1}{400}\right)&>19200\sum_{j=0}^{14}(n-5)^j,\\
 n^4(8n-29)^2\left(H(u_+)-\frac{1}{400}\right)&>7\sum_{j=0}^6(n-5)^j.
 \end{aligned}
\]
By concavity, $H(u)>\frac{1}{400}$ on $[u_-,u_+]$. Thus \eqref{eq:index-quadratic} gives $P(z)>\frac{1}{400}$.

Suppose now that $0\le z^2<u_-$. Define the function $\Phi$ on $[0,\infty)$ by
\[
 \Phi(s)=\alpha\left(\frac{n-1}{2n}-s\right)
 +\frac{1-s}{2n}-s^2-\frac{1}{6}
 +\frac{\psi(ns)}{n}-2\sqrt{\alpha s}\left(1-\frac{1}{2n}-s\right).
\]
Using $\beta z\ge-\sqrt\alpha\,|z|$ and \eqref{eq:middle-root} in \eqref{eq:polyP}, we obtain
\[
 P(z)\ge\Phi(z^2).
\]
At the left endpoint $u_-$, we have $-\frac{3}{n}<L(u_-)<0$ and equality in the first inequality of \eqref{eq:psi-low}. Since $\frac{59n^2-20n-300}{n^4}$ decreases for $n\ge5$, it follows that
\[
 u_-<\frac{9(59n^2-20n-300)}{80n^4}\le\frac{387}{2000}<\frac{1}{5},
 \qquad
 -\sqrt{\alpha u_-}=\frac{\alpha(8n-29)}{7n+15}L(u_-).
\]
Thus \eqref{eq:psi-low} gives $\Phi(u_-)>H(u_-)>\frac{1}{400}$. For $0<s\le\frac{1}{5}$, the bounds $\psi'(ns)\le\psi'(0)<\frac{5}{4}$ and $\sqrt\alpha>\frac{3}{4}$ yield
\[
 \begin{aligned}
 \Phi'(s)&=\psi'(ns)-\alpha-\frac{1}{2n}-2s-\sqrt{\alpha}\,\frac{1-\frac{1}{2n}-3s}{\sqrt s}\\
 &<\frac{5}{4}-\frac{9}{16}-2s-\frac{3}{2}\left(\frac{9}{10}-3s\right)<0.
 \end{aligned}
\]
Since $\Phi$ is continuous at $0$, we have $P(z)\ge\Phi(z^2)\ge\Phi(u_-)>\frac{1}{400}$. This proves \eqref{eq:middle-index}.

Combining \eqref{eq:length-bound} and \eqref{eq:middle-index}, we obtain
\[
 S\ell^2<400\pi^2(1+n\alpha).
\]
Thus $M$ has finite diameter. Since $M$ is complete, the Hopf--Rinow theorem implies that $M$ is compact.
\end{proof}

\begin{proof}[Proof of Corollary~\ref{cor:gap}]
It suffices to consider $n<S\le2n$. By Theorem~\ref{thm:main}, $M$ is compact. For $n\le4$, the proof of Theorem~\ref{thm:main} shows that the only possibility is $n=3$, $S=6$, with image congruent to the minimal Cartan hypersurface in $\mathbb S^4(1)$.

Let $n\ge5$. Passing to the unit normal double cover if necessary, we may assume that $M$ is oriented and $f_3$ is globally constant, as in the proof of Theorem~\ref{thm:main}. By the rigidity theorem of Ge--Tan--Yan--Zhang~\cite[Theorem~1.1]{ge} or Guan~\cite[Theorem~1.1]{guan}, we have $S=2n$ and the immersion is locally congruent to a minimal Cartan hypersurface.

After an isometry of the sphere, an open subset of $M$ is mapped into a fixed minimal Cartan hypersurface. Analyticity and connectedness extend this inclusion to all of $M$. The image is open by local congruence and closed by compactness, so it coincides with the hypersurface.

Conversely, the minimal Cartan hypersurfaces occur in dimensions $n=3,6,12,24$ and have principal curvatures $0,\sqrt{3},-\sqrt{3}$, each of multiplicity $\frac{n}{3}$~\cite{cartan}. Thus
\[
 S=\frac{n}{3}(0+3+3)=2n,\qquad f_3=0.\qedhere
\]
\end{proof}

In the equality case of Corollary~\ref{cor:gap} with $n\ge5$, every geodesic segment of length $\ell>\pi\sqrt{\frac{n-1}{n-4}}$ admits a fixed-endpoint variation with negative second variation of length. Indeed, parametrize the segment by arc length and choose parallel orthonormal fields $E_1,\ldots,E_{n-1}$ perpendicular to the tangent. For $V_j(s)=\sin\left(\frac{\pi s}{\ell}\right)E_j(s)$, the bound $\operatorname{Ric}_g\ge(n-4)g$ and \eqref{eq:index} give
\[
 \sum_{j=1}^{n-1} I(V_j,V_j)
 \le\frac{\ell}{2}\left(\frac{(n-1)\pi^2}{\ell^2}-(n-4)\right)<0.
\]
Hence $I(V_j,V_j)<0$ for some $j$.

\begin{proof}[Proof of Corollary~\ref{cor:higher-codimension}]
The codimension reduction theorem of Li--Xu~\cite{lixu} gives two possibilities. If the image lies in a totally geodesic $\mathbb S^{n+1}(1)$, let $\nu$ be a local unit normal to the hypersurface in this subsphere. Since $A_\xi=\langle\xi,\nu\rangle A$, the maximum of $\tr(A_\xi^3)$ over unit normals is $|f_3|$. On a connected neighborhood in the given open set, $f_3$ is therefore constant by continuity. Corollary~\ref{cor:gap} now gives $S=2n$, compactness of $M$ and the Cartan classification.

Otherwise $S=2n$ and $X$ is a Riemannian covering onto a standard minimal product of three spheres in a totally geodesic $\mathbb S^{n+2}(1)$. Each factor of dimension $k$ has radius $\sqrt{\frac{k}{n}}$. The second fundamental form is parallel. If one factor is a circle, the universal cover of the product gives a noncompact example with $S=2n$.
\end{proof}

\bigskip
\noindent\textbf{Acknowledgements.}
We thank Professors Hongwei Xu and Entao Zhao for helpful discussions and suggestions. This work was supported by the Natural Science Foundation of Zhejiang Province (Grant No.~LZ27A010007).

\bigskip
\noindent\textbf{Disclosure of Resources.}
We used ChatGPT (OpenAI) for English editing and some mathematical calculations.
In Sections~\ref{sec:spectrum} and~\ref{sec:compact}, it helped us check the polynomial expansions for $\mathcal D(u)$ and the estimates involving $\alpha$ and $\beta$.
We independently verified these calculations and take full responsibility for the manuscript.

\end{document}